\documentclass[11pt,reqno]{amsart}

\usepackage{amsfonts, amsthm, amsmath}
\allowdisplaybreaks[4]

\usepackage{rotating}

\usepackage{tikz}

\usepackage{graphics}

\usepackage{amssymb}

\usepackage{circledsteps}
\usepackage[T1]{fontenc}
\usepackage{lmodern}

\usepackage{microtype}

\usepackage{amsmath}

\usepackage{amscd}

\usepackage[utf8]{inputenc}

\usepackage{t1enc}

\usepackage[mathscr]{eucal}

\usepackage{indentfirst}

\usepackage{graphicx}

\usepackage{graphics}

\usepackage{pict2e}

\usepackage{mathrsfs}

\usepackage{enumerate}

\usepackage{color}
\usepackage{epic}

\usepackage{framed}
\usepackage{booktabs}
\usepackage{ifthen}
\IfFileExists{mathabx.sty}{\usepackage{mathabx}}{}

\usepackage{cite}

\usepackage{hyperref}
\hypersetup{hidelinks}

\numberwithin{equation}{section}
\theoremstyle{plain}

\theoremstyle{definition}

\newtheorem*{example}{Example}

\newtheorem{?}[theorem]{Problem}

\newtheoremstyle{named}{}{}{\itshape}{}{\bfseries}{.}{.5em}{#1\thmnote{ #3}}
\theoremstyle{named}

\newcommand{\orcid}[1]{\href{https://orcid.org/#1}{\textsuperscript{\textregistered}}}

\newcommand{\qp}[1]{(q;q)_{#1}}
\newcommand{\qpp}[1]{(q^2;q^2)_{#1}}
\newcommand{\gb}[3]{{\genfrac{[}{]}{0pt}{}{#1}{#2}}_{#3}}
\newcommand{\E}{\mathsf E}
\newcommand{\Odd}{\mathsf O}
\newcommand{\len}{\ell}

\newcommand{\one}{\mathbf 1}

\newcommand{\SumS}{\sum_{p\in S}p}
\newcommand{\step}[1]{\par\medskip\noindent\textbf{#1}\enspace}
\newcommand{\qn}[1]{(q;q)_{#1}}
\newcommand{\Qn}[1]{(Q;Q)_{#1}}
\newcommand{\maj}{\operatorname{maj}}
\newcommand{\ind}{\mathbf1}
\newcommand{\Ev}{\mathsf E}
\newcommand{\Od}{\mathsf O}

\newcommand{\f}[1]{\ifthenelse{\equal{#1}{1}}{(q;q)_\infty}{(q^{#1};q^{#1})_{\infty}}}

\begin{document}
\title[Combinatorial proofs and refinements of three triple sums]{Combinatorial proofs and refinements of three triple sums of Wei, Yu and Ruan}

\author[H. Li]{Haijun Li
}
\address[Haijun Li]{College of Mathematics and Statistics, Chongqing University, Chongqing 401331, P.R. China}
\email{lihaijun@cqu.edu.cn}

\address[Haijun Li]{Fakult\"at f\"ur Mathematik, Universit\"at Wien,
Oskar-Morgenstern-Platz~1, A-1090 Vienna, Austria}
\email{a12648262@unet.univie.ac.at}

\author[M.\ J.\ Schlosser]{Michael J.\ Schlosser}
\address[Michael J.\ Schlosser]{Fakult\"at f\"ur Mathematik, Universit\"at Wien,
Oskar-Morgenstern-Platz~1, A-1090 Vienna, Austria}
\email{michael.schlosser@univie.ac.at}
\urladdr{http://www.mat.univie.ac.at/{\textasciitilde}schlosse}
\date{\today}
\dedicatory{Dedicated to Krishnaswami Alladi on his 70th birthday}

\begin{abstract}
We give combinatorial proofs and refinements of three triple-sum identities
of Wei, Yu and Ruan. For the positive identity, a staircase bijection on
pairs of strict partitions identifies the third summation index with a
statistic on consecutive odd--even parts, yielding both a refinement that
marks the complementary pairs independently and a polynomial identity
with a length-dependent bound. For the two signed identities, we construct a
common sign-reversing involution and give a weight-preserving bijection from
its fixed points, with a choice of terminal colour in odd degree, to pairs of
strict partitions. The underlying major-index formula for binary words with
prescribed pair multiplicities also gives combinatorial interpretations of
the even and odd Rogers--Szeg\H{o} recurrences of Lascoux recorded by
Berkovich and Warnaar.
A partition bijection related to this formula gives
two quadratic identities of Xu and Ma and a refinement by the total
number of parts.
\end{abstract}


\maketitle


\bigskip\bigskip
\section{Introduction}\label{sec:intro}

Identities of the Rogers--Ramanujan type---expressing $q$-hypergeometric series
as infinite products and interpreting them as equalities between classes of
integer partitions---occupy a central place in the theory of partitions and
basic hypergeometric series. Following Rogers's original proof of the
Rogers--Ramanujan identities \cite{Rog} and their subsequent rediscovery by
Ramanujan, Slater \cite{Sla} compiled a systematic list of over a hundred
single-sum identities of this form. Higher-modulus and multi-sum generalizations
were initiated by Gordon's combinatorial theorem \cite{Gor} and its analytic
counterpart due to Andrews \cite{And74} (the Andrews--Gordon identities).
Since then, multi-sum Rogers--Ramanujan type identities have been studied from
many perspectives, including lattice paths and multiple basic hypergeometric
series \cite{ABr}, modular and arithmetic frameworks \cite{GOW}, and
computer-assisted searches such as those of Kanade and Russell
\cite{KR15,KR19}, several of whose conjectures were subsequently proved or
reduced in \cite{BJSM}.

A closely related line of research, to which Alladi has made
foundational contributions, connects representation theory of affine Lie
algebras to multi-colour partition identities. In his investigation of
level~$3$ standard modules for the twisted affine Lie algebra $A_2^{(2)}$,
Capparelli conjectured two Rogers--Ramanujan type partition identities
\cite{Cap93}; Andrews \cite{And94} proved the first identity via $q$-trinomial coefficients, and Capparelli
\cite{Cap96} established both identities through vertex-operator
constructions. In their study of these identities, Alladi,
Andrews and Gordon \cite{AAG} used the method of weighted words to
give a combinatorial proof and a three-parameter refinement of Capparelli's
theorem. This perspective has inspired extensive work on multi-colour
partition identities, multi-sum representations, and bounded polynomial
analogues, including Kur\c{s}ung\"oz's Andrews--Gordon type series for
Capparelli's and G\"ollnitz--Gordon's identities \cite{Kur} and the recent
investigations of Alamoudi and Alladi \cite{AA,AA2}.

In the recent literature on multi-sum Rogers--Ramanujan type identities,
Cao and Wang \cite[Eq.~(3.28)]{CW} proved the double-sum identity
\[
 \sum_{i,j\ge0}\frac{(-1)^j u^{i+j}q^{i^2+2ij+2j^2}}{(q;q)_i(q^2;q^2)_j}
 =(-uq;q^2)_\infty ,
\]
for which Fu and Li \cite[Theorem~1.2, Eq.~(1.4)]{FL} gave a combinatorial proof.
As Cao and Wang observed in \cite[Remark~2]{CW}, the identity also follows
from a constant-term identity of Lovejoy \cite[Eq.~(1.7)]{Lov}, who gave a
partition interpretation of the latter. Seeking a
two-parameter extension led the first author to a triple sum that Wei, Yu and
Ruan \cite[Eq.~(1.10)]{WYR} had evaluated by contour integration.
Other decompositions of strict partitions for triple sums appear in
\cite{HL}.

Throughout the paper we write $(z;q)_n=\prod_{h=0}^{n-1}(1-zq^h)$ (with
$(z;q)_\infty=\lim_{n\to\infty}(z;q)_n$ for $|q|<1$), use a list of arguments
for a product of shifted factorials, and put $T_n=\binom{n+1}{2}$. The Gaussian
coefficient is $\gb{n}{k}{q}=(q;q)_n/((q;q)_k(q;q)_{n-k})$ for $0\le k\le n$,
and zero otherwise. In two independent colour variables $a,b$, the positive
triple sum reads
\begin{equation}
 \sum_{i,j,k\ge0}
 \frac{(-aq;q)_i\, b^{j}(ab)^k\,q^{T_{i+j+2k}+\binom j2}}
      {\qp{i}\qp{j}\qpp{k}}
 =(-q;q)_\infty(-aq^2,-bq;q^2)_\infty .                  \label{eq:main}
\end{equation}
This is \cite[Eq.~(1.10)]{WYR} with their parameters $(X,Y)=(-aq,b/a)$, with
the case $a=0$ following coefficientwise. The first author's parameters are
$a=x$, $b=xy$. For $q\ne0$, the specialization $a=-1/q$, $b=u$ leaves only
$i=0$ and gives the Cao--Wang identity after renaming the remaining indices.

Wei, Yu and Ruan also obtained two signed companion identities
\cite[Eqs.~(1.11), (1.12)]{WYR}. In their parameters \(x,y\), writing
\(J=j+k+\ell\) in each summand, these are
\begin{align}
 &\sum_{j,k,\ell\ge0}
 \frac{(x^2y^2;q^2)_k\,x^j y^{2j+2\ell}(-1)^{j+k}
        q^{J(J-1)+\ell^2+k}}
      {(q;q)_j(q^2;q^2)_k(q^2;q^2)_\ell}
 \notag\\*
 &\qquad=
 \frac{(q;q^2)_\infty}{2}
 \bigl\{(xy,-y;q)_\infty+(-xy,y;q)_\infty\bigr\},
 \label{eq:wyr-even}\\[3pt]
 &\sum_{j,k,\ell\ge0}
 \frac{(x^2y^2;q^2)_k\,x^j y^{2j+2\ell}(-1)^{j+k}
        q^{J(J-1)+\ell^2+3k}}
      {(q;q)_j(q^2;q^2)_k(q^2;q^2)_\ell}
 \notag\\*
 &\qquad=
 \frac{(q;q^2)_\infty}{2(y/q-xy)}
 \bigl\{(xy,-y/q;q)_\infty-(-xy,y/q;q)_\infty\bigr\}.
 \label{eq:wyr-odd}
\end{align}
In \eqref{eq:wyr-odd} we take \(q\ne0\), and at \(y/q=xy\) the
quotient is understood by continuity.

We give combinatorial proofs of all three identities. For the positive
triple sum, we construct a weight-preserving staircase bijection on
pairs of strict partitions
$(\lambda,\gamma)$, where $\lambda$ is unmarked and $\gamma$ is coloured
by parity. In the spirit of the strict-partition decompositions of
\cite{AAG,AA2} and the staircase approach to analytic sum-sides \cite{KR19},
we split $\lambda$ at the cardinality of $\gamma$ and read the alternating
parity words on the resulting levels. This identifies the third summation
index $k$ with the number of consecutive odd--even pairs whose reverse
rank is absent from $\lambda$, and allows the two classes of pairs to
be marked independently. Marking the large unmarked parts recovers the
refined Capparelli generating function of \cite[Eq.~(7.2)]{AA}, while
choosing the parity bounds separately in each unmarked-length coefficient
of the bounded Capparelli polynomials of
\cite[\S7, Eqs.~(7.10)--(7.13)]{AA} gives the product side of our finite
identity.

The two products on the right of each signed identity are related by
simultaneous sign reversal of their arguments, so the sum in
\eqref{eq:wyr-even} and the difference in \eqref{eq:wyr-odd} select terms
of even and odd total degree, respectively, in the two product arguments.
In Section~\ref{sec:signed}, a common sign-reversing involution leaves fixed
points which we identify bijectively, after choosing a terminal colour in odd degree, with pairs
of strict partitions into nonnegative parts. The construction uses a
major-index formula for binary words with prescribed pair multiplicities,
which can also be deduced from the graphical major index of Foata and
Zeilberger \cite{FZ}. Accounting
for the terminal letter in the odd case gives the Rogers--Szeg\H{o}
generating functions and Lascoux recurrences recorded by Berkovich
and Warnaar \cite[Eqs.~(8.8a,b), (8.9), (8.11)]{BW}, as well as their
quadratic transformation \cite[Cor.~2.1, Eq.~(2.5)]{BW} (cf.\ also
\cite[\S5]{BU}).

The analytic proof below singles out the summation index that we
interpret in Section~\ref{sec:staircase}. There the staircase bijection
gives the positive identity and explains the refinements obtained by
marking parts and imposing a finite bound. In Section~\ref{sec:pair-major}
we count binary words with prescribed adjacent pairs. The resulting
major-index formula yields the Rogers--Szeg\H{o} recurrences and leads to
the partition proofs and finite refinement of the Xu--Ma identities.
Section~\ref{sec:signed} then uses the formula to enumerate the fixed
points of a common involution for the two signed identities.
Appendix~\ref{app:long-blocks} extends the word construction to longer
blocks in which the letter changes at most once.\par

We begin with an analytic proof of \eqref{eq:main}, since the index in
its terminating $q$-Chu--Vandermonde sum is precisely the one that the
staircase bijection interprets.

For \(r,n\ge0\), put \(M=r+n\). By the finite \(q\)-binomial theorem
\cite[Exercise~1.2(vi)]{GR}, the factor on the series side of \eqref{eq:main} expands as
\[
 (-aq;q)_i=\sum_{m=0}^i \gb{i}{m}{q}\,a^m q^{T_m}.
\]
Writing \(i=m+s\), we have \(m=r-k\) and \(j=n-k\) in the coefficient
of \(a^rb^n\), since the colour monomial is \(a^{m+k}b^{j+k}\).
Euler's identity sums the remaining \(s\)-dependence and gives
\[
 q^{r(r+1)+n^2}(-q^{M+1};q)_\infty
 \sum_{k=0}^{\min(r,n)}
 \frac{q^{(r-k)(n-k)}}{(q;q)_{r-k}(q;q)_{n-k}(q^2;q^2)_k}.
\]
For $q\ne0$, reversal of the two finite factorials makes the sum
\[
 \frac{q^{rn}}{(q;q)_r(q;q)_n}
 {}_2\phi_1\!\left(\begin{matrix}q^{-n},q^{-r}\\-q\end{matrix};q,q\right)
 =\frac{(-q;q)_M}{(q^2;q^2)_r(q^2;q^2)_n}
\]
by the terminating \(q\)-Chu--Vandermonde summation \cite[Eq.~(1.5.3)]{GR}.
Restoring the prefactor and using
\((-q;q)_M(-q^{M+1};q)_\infty=(-q;q)_\infty\) now gives
\[
 (-q;q)_\infty\frac{q^{r(r+1)+n^2}}{(q^2;q^2)_r(q^2;q^2)_n}.
\]
On the product side, Euler's identity with base \(q^2\) gives this same
coefficient by expanding \((-aq^2;q^2)_\infty\) and \((-bq;q^2)_\infty\)
separately. At \(q=0\) both sides of \eqref{eq:main} are one.

\section{A staircase bijection for the positive triple sum \texorpdfstring{\eqref{eq:main}}{}}\label{sec:staircase}

On the product side we consider pairs of strict partitions
\((\lambda,\gamma)\), writing \(|\cdot|\) for total size and \(\#\) for
cardinality. The parts of \(\lambda\) are unmarked, whereas the parts of
\(\gamma=(g_1<\cdots<g_M)\) are marked by their parity, with \(w_t=\E\)
or \(\Odd\) according to the parity of \(g_t\). The same value may occur
in both partitions.

We assign levels to the marked parts so that their parities alternate at
each level. The factorization of the resulting words will account for
the odd--even pairs in the triple sum.

The number \(M\) of marked parts determines where to split \(\lambda\).
The parts in \(H=\lambda\cap[1,M]\) will enter the levels of the marked
parts, while the \(s\) parts above \(M\) have the unique form
\(M+p+u_p\) for \(1\le p\le s\), with \(0\le u_1\le\cdots\le u_s\).
Put \(U=(u_1,\ldots,u_s)\) and \(L=M+s\), and assign to \(g_t\) the
nonnegative integer
\begin{equation}
 h_t=g_t-t+\#\{d\in H:M-t<d\le M\},\qquad 1\le t\le M .       \label{eq:levels}
\end{equation}
The levels \(h_t\) weakly increase because both terms in
\eqref{eq:levels} are weakly increasing in \(t\). A part \(d\in H\)
increases the last \(d\) levels by one, so summing the levels accounts
for the total size of \(H\) together with the size of \(\gamma\) after
staircase removal. Consequently
\begin{equation}
 |\lambda|+|\gamma|=T_L+|U|+\sum_{t=1}^M h_t,                 \label{eq:weight}
\end{equation}
since \(T_M+Ms+T_s=T_L\).

Put \(g_0=h_0=0\), \(w_0=\E\), and \(\epsilon_t=\one_{\{M-t+1\in H\}}\).
The successive differences satisfy
\[
 h_t-h_{t-1}=g_t-g_{t-1}-1+\epsilon_t .
\]
Thus consecutive letters at the same level have opposite parities,
and comparison with the initial letter \(w_0\) shows that, if level zero
occurs, its first letter is \(\Odd\).

To recover the original partitions, start with a weakly increasing list of nonnegative levels
whose letters satisfy the two conditions above, and set
\(\delta_t=\one_{\{w_t=w_{t-1}\}}\). These conditions imply
\(v_t=h_t-h_{t-1}-\delta_t\ge0\), including at \(t=1\). We then recover
\(\epsilon_t=v_t\bmod 2\) and
\(g_t-g_{t-1}=1+\delta_t+2\lfloor v_t/2\rfloor\), which gives the
indicated parities and determines \(H\). The entries of \(U\) restore
the parts of \(\lambda\) above \(M\).

Splitting an unmarked partition at the number of marked parts and adding
the conjugate of its small parts also occur in the Alladi--Andrews--Gordon
correspondence \cite{AAG} and its extension \cite[proof of Theorem~2,
Steps~1--5]{AA2}. We use the parity words on the individual levels to recover
the three indices in \eqref{eq:main}.

At each level \(h\ge0\), read the parity letters in order of increasing
marked part. An alternating word, including the empty word, factors uniquely as
\begin{equation}
 \E^{e_h}(\Odd\E)^{d_h}\Odd^{o_h},
 \qquad e_h,o_h\in\{0,1\},\quad d_h\ge0 .                  \label{eq:word}
\end{equation}
Indeed, removing the initial \(\E\) and the terminal \(\Odd\) whenever
they are present leaves a word consisting of \(\Odd\E\) pairs, and the
boundary condition at level zero gives \(e_0=0\). We record the
resulting data in four lists.
\begin{center}\renewcommand{\arraystretch}{1.18}
\begin{tabular}{@{}lll@{}}
\toprule
List & Entries & Number\\
\midrule
\(U\) & nonnegative levels of the large unmarked parts & \(s\)\\
\(A\) & distinct positive levels with \(e_h=1\) & \(m\)\\
\(B\) & distinct nonnegative levels with \(o_h=1\) & \(j\)\\
\(D\) & \(d_h\) copies of each nonnegative level \(h\) & \(k=\sum_h d_h\)\\
\bottomrule
\end{tabular}\end{center}
These lists reconstruct every level word by \eqref{eq:word}, and their
lengths give \(M=m+j+2k\), \(i:=s+m\), and \(L=i+j+2k\).
Since each \(\Odd\E\) pair supplies one letter of each parity, the
exponents of \(a\) and \(b\) are \(m+k\) and \(j+k\), respectively.

To obtain the factor \((-aq;q)_i\), merge \(U\) and \(A\) in decreasing order to form
\(\rho_1\ge\cdots\ge\rho_i\), placing the \(A\)-entry last in any
group of ties that contains one, and let \(S\subseteq[1,i]\) consist
of the positions of those entries. This tie convention and the
positivity of every \(A\)-entry ensure a strict drop
\(\rho_p>\rho_{p+1}\) for each \(p\in S\), with \(\rho_{i+1}=0\).
We may therefore remove one column of height \(p\) for each
\(p\in S\), leaving the weakly decreasing nonnegative sequence
\[
 P_t=\rho_t-\#\{p\in S:p\ge t\},\qquad 1\le t\le i.
\]
Conversely, adding these columns to any such \(P\) makes the entries in
positions \(S\) positive and distinct, and places each of them last in
its group of ties. Selecting them recovers \(A\), with the other
entries giving \(U\). In particular, \(|A|+|U|=|P|+\SumS\).

To treat the two remaining sequences, subtract \(0,1,\ldots,j-1\) in order from \(B=\{b_1<\cdots<b_j\}\)
and reverse the list to obtain \(C\), while for \(D\) we need only
place its entries in decreasing order. This gives two arbitrary
nonnegative partition sequences of lengths \(j\) and \(k\), with
the total weight of the original pair now given by
\[
 T_{i+j+2k}+\binom j2+\SumS+|P|+|C|+2|D|.
\]
With \(a=x,\ b=xy\), the colour monomial is \(x^{\#S+j+2k}y^{j+k}\).
The series-side tuple \((i,j,k;S,P,C,D)\) has a unique preimage by
reversing the steps of the construction, so the weight calculation
proves \eqref{eq:main} coefficientwise. When \(|q|<1\), evaluation
of the product at \((|a|,|b|,|q|)\) majorizes the expanded series,
which gives absolute convergence.

The indices can also be read directly from the original pair of partitions.
A pair \(\Odd\E\) in \eqref{eq:word} consists of successive marked parts
\(g_t,g_{t+1}\) at the same level. By \eqref{eq:levels}, this happens for an
odd \(g_t\) exactly when \(g_{t+1}=g_t+1\) and \(M-t\notin\lambda\).
Hence
\begin{equation}
 k=\#\{1\le t<M:g_t\text{ is odd},\ g_{t+1}=g_t+1,\ M-t\notin\lambda\}.
                                                               \label{eq:k}
\end{equation}
If \(r\) and \(n\) are the numbers of even and odd marked parts, then
\(j=n-k,\ \#S=r-k,\ i=s+r-k\).

\begin{example}
Let \(\lambda=\{1,4,9,12\}\) and
\(\gamma=\{1,2,3,4,6,9,10\}\).
The three odd--even pairs have reverse ranks \(6,4,1\), in order, and
only \(6\) is absent from \(\lambda\), so \(k=1\). The levels and letters are
\[
 (h_1,\ldots,h_7)=(0,0,0,1,2,4,5),\qquad
 (w_1,\ldots,w_7)=(\Odd,\E,\Odd,\E,\E,\Odd,\E).
\]
Hence \(A=\{1,2,5\}, B=\{0,4\}, D=(0)\) and \(U=(1,3)\), and merging
\(A\) and \(U\) gives \((5,3,2,1,1)\), with positions \(1,3,5\) selected.
The image is
\[
 (i,j,k)=(5,2,1),\quad S=\{1,3,5\},\quad
 P=(2,1,0,0,0),\quad C=(3,0),\quad D=(0).
\]
Both objects have weight \(a^4b^3q^{61}=x^7y^3q^{61}\).
\end{example}

To recover the finite sum in the analytic proof, fix \(r,n\) and require all parts of \(\lambda\) to be at most
\(M=r+n\), so that \(s=0\), \(i=r-k\), and \(S=[1,i]\).
Removing a common factor \(q^{r(r+1)+n^2}\) gives
\begin{equation}
 \sum_{k=0}^{\min(r,n)}
 \frac{q^{(r-k)(n-k)}}{\qp{r-k}\qp{n-k}\qpp{k}}
 =\frac{(-q;q)_{r+n}}{\qpp{r}\qpp{n}}
 =\frac{1}{\qp{r+n}}\gb{r+n}{r}{q^2}.                       \label{eq:chu}
\end{equation}
Here \(T_{r+n}+T_{r-k}+\binom{n-k}{2}-r(r+1)-n^2=(r-k)(n-k)\).
This gives a bijective interpretation of the terminating \(q\)-Chu--Vandermonde
evaluation in the coefficient extraction above, including its summation index.

If we give each part of \(\lambda\) above \(M\) an extra weight
\(c\), then \(s=i-\#S\) identifies exactly where this weight occurs
in the series-side data, and the same map proves
\begin{align}
 &\sum_{i,j,k\ge0}
 \frac{\prod_{p=1}^i(c+a q^p)\,b^j(ab)^k\,q^{T_{i+j+2k}+\binom j2}}
      {\qp{i}\qp{j}\qpp{k}} \notag\\[-1pt]
 &\hspace{8mm}=
 \sum_{r,n\ge0}\frac{a^rb^nq^{r(r+1)+n^2}}{\qpp{r}\qpp{n}}\,
 (-q;q)_{r+n}(-cq^{r+n+1};q)_\infty .                        \label{eq:capp}
\end{align}
The right side is the refined Capparelli generating function in
\cite[Eq.~(7.2)]{AA}, with their two colour parameters set to \(a,b/q\).
At \(c=1\) it factors as in \eqref{eq:main}. The specialization \(b=0,\ c=1\)
is Lebesgue's identity.

The same bijection yields a polynomial identity when we impose bounds on the two partitions.
Fix \(N\ge0\). Bound the product-side partitions by
\begin{equation}
 \max\lambda\le N,\qquad \max\gamma+\len(\lambda)\le N,          \label{eq:bound}
\end{equation}
where \(\len(\lambda)\) denotes the number of parts of \(\lambda\) and \(\max\varnothing=0\).
For \(s,m,j,k\ge0\) put \(L=s+m+j+2k\), \(K=N-L\).
The restriction \eqref{eq:bound} gives the polynomial identity
\begin{align}
 &\sum_{\substack{s,m,j,k\ge0\\L\le N}}
 a^{m+k}b^{j+k}q^{T_L+T_m+\binom j2}
 \gb{K+s}{s}{q}\gb{K}{m}{q}
 \gb{K+1}{j}{q}\gb{K+k}{k}{q^2} \notag\\
 &\qquad =
 \sum_{\ell=0}^{N}q^{T_\ell}\gb{N}{\ell}{q}\,
  (-aq^2;q^2)_{\lfloor(N-\ell)/2\rfloor}
  (-bq;q^2)_{\lceil(N-\ell)/2\rceil}.                          \label{eq:finite}
\end{align}
A Gaussian polynomial with lower index greater than its upper index is zero.

\begin{proof}
If \(\gamma\) is nonempty, its largest level satisfies
\[
 L+h_M=g_M+s+\#H=\max\gamma+\len(\lambda).
\]
For the unmarked parts, \(L+u_s=\max\lambda\) if \(U\) is nonempty,
while all unmarked parts are at most \(M=L\) if \(U\) is empty. If \(\gamma\) is
empty, the second bound in \eqref{eq:bound} follows from the first.
Together these observations show that \eqref{eq:bound} is equivalent
to \(L\le N\) with every entry of \(U,A,B,D\) at most \(K=N-L\).

In the order \(U,A,B,D\), the four Gaussian polynomials on the left count
a weak list in \([0,K]\), a subset of \([1,K]\), a subset of \([0,K]\), and a
weak list in \([0,K]\) whose weight is doubled. The factors \(q^{T_m}\) and
\(q^{\binom j2}\) record the minimal staircases removed from the two subsets.
On the right, choosing the \(\ell\) distinct unmarked parts in
\([1,N]\) leaves the marked even and odd parts to be chosen independently
from \([1,N-\ell]\). Thus both sides enumerate \eqref{eq:bound} in their
respective coordinates.
\end{proof}

As \(N\to\infty\), every partition pair of a given weight is eventually
included, so \eqref{eq:finite} recovers \eqref{eq:main} coefficientwise.

The bounds in \cite[\S7, Eqs.~(7.10)--(7.13)]{AA} give another
description of the polynomial on the right of \eqref{eq:finite}.
Since our upper bound on the marked parts depends on the number of
unmarked parts, we first fix that number and then choose the two parity bounds. Let \(F_{N;P,R}(a,b;t)\) be the product-side
polynomial of \cite[Eqs.~(7.10), (7.11)]{AA} with their upper
bounds \((L,M_1,M_2)=(N,P,R)\), their odd colour set to \(b/q\),
and with \(t\) marking \emph{all} unmarked parts. In their notation,
this means setting \(c=t\) and replacing \((-q;q)_{r+n}\) by
\((-tq;q)_{r+n}\) in the coefficient with \(r\) even and \(n\) odd
marked parts. Thus, for \(N\ge P+R\),
\begin{align*}
 F_{N;P,R}(a,b;t)
 &=\sum_{r=0}^{P}\sum_{n=0}^{R}
 a^rb^n q^{2T_r+n^2}
 \gb{P}{r}{q^2}\gb{R}{n}{q^2}
 (-tq;q)_{r+n}(-tq^{r+n+1};q)_{N-r-n}\\
 &=(-tq;q)_N(-aq^2;q^2)_P(-bq;q^2)_R .
\end{align*}
In Alamoudi--Alladi, \(c\) marks the unmarked parts above \(r+n\),
so the replacement in the first factor records the unmarked parts at
most \(r+n\) as well. At \(t=1\), the two unmarked factors already
combine to \((-q;q)_N\).

Write \(P_\ell=\lfloor(N-\ell)/2\rfloor\) and
\(R_\ell=\lceil(N-\ell)/2\rceil\). The right-hand side of
\eqref{eq:finite} is exactly
\[
    \sum_{\ell=0}^N [t^\ell]F_{N;P_\ell,R_\ell}(a,b;t).
\]
Indeed, the finite \(q\)-binomial theorem gives
\([t^\ell](-tq;q)_N=q^{T_\ell}\gb{N}{\ell}{q}\).
The extraction therefore allows the parity bounds to depend on the
length coefficient, starting from the fixed bounds of
\cite[Eqs.~(7.10)--(7.13)]{AA}.

To see how the dependence on \(\ell\) affects the result, write \(P_N(a,b)\)
for the common polynomial in \eqref{eq:finite} and put
\(p=\lfloor N/2\rfloor,\ r=\lceil N/2\rceil\). Its degrees in \(a,b\)
are \(p,r\), respectively, so equality with \(F_{N;P,R}(a,b;1)\) would
force \(P=p,\ R=r\). A contribution to \(a^p b^r\) requires all of
\(1,\ldots,N\) to occur as marked parts. The bound \eqref{eq:bound}
then forces \(\lambda\) to be empty, whereas under the fixed bounds
\(\lambda\) may be any subset of \(1,\ldots,N\). Hence
\[
 [a^p b^r]P_N(a,b)=q^{T_N},\qquad
 [a^p b^r]F_{N;p,r}(a,b;1)=q^{T_N}(-q;q)_N ,
\]
which distinguishes the two polynomials for every \(N\ge1\).
Equation (7.7) of \cite{AA}
also uses coefficient extraction to shift a bound, with a separate
even-colour factor. The comparison here uses the two-colour bounds
of their equations (7.10)--(7.13).

We can refine the positive triple sum further by distinguishing two kinds of consecutive marked parts.
Retain the partitions $\lambda,\gamma$, with $e,o$ denoting the numbers
of even and odd marked parts. For each complete pair
\(g_t=2d-1,\ g_{t+1}=2d\) of reverse rank \(M-t\), give the pair weight
\(u\) if \(M-t\notin\lambda\) and weight \(v\) if \(M-t\in\lambda\).
We denote the two counts by \(k,c\), so that \(k\) is the third summation
index in \eqref{eq:main}.
For \(\gamma=(1,2)\), the choices \(\lambda=\varnothing,(1)\)
give respectively \(ab\,u q^3\) and \(ab\,v q^4\).
In the worked example above, the reverse ranks \(4\) and \(1\)
belong to \(\lambda\), whereas \(6\) does not, so that \((k,c)=(1,2)\)
and the refined weight is \(a^4b^3uv^2q^{61}\).

\step{Proposition 1.} Put $Q=q^2$. With the sum over both strict partitions,
\begin{align}
 \sum_{\lambda,\gamma} a^e b^o u^k v^c q^{|\lambda|+|\gamma|}
  &=\sum_{L\ge0} q^{T_L}[z^L]\,
  \frac{\displaystyle\prod_{h\ge0}
  \big(1+(b+aq)zq^h+vab z^2q^{2h+1}\big)}
  {(z;q)_\infty(uabz^2;Q)_\infty}. \label{split}
\end{align}
\textit{Proof.} Use the level coordinates of \eqref{eq:levels} and the alternating words of \eqref{eq:word}. For an odd--even transition, \(h_{t+1}-h_t=g_{t+1}-g_t-1+
\ind_{\{M-t\in\lambda\}}\), with \(g_{t+1}-g_t-1\) even and nonnegative.
Thus a complete pair counted by \(k\) lies at one level, so \(k=\sum_h d_h\).
A complete pair counted by \(c\) ends level \(h\) with \(\Od\) and
starts level \(h+1\) with \(\Ev\), and conversely. Consequently
\(c=\sum_{h\ge0}o_h e_{h+1}\), and the four choices for
\((o_h,e_{h+1})\) give the four terms of the local polynomial in
\eqref{split}, whose two denominators count \(U\) and the repeated
pairs, respectively. \hfill\(\square\)

Writing \(R(\gamma)\) for the set of reverse ranks of its complete pairs,
one can sum over \(\lambda\) explicitly. The left side of \eqref{split} becomes
\[
 \sum_\gamma a^eb^oq^{|\gamma|}
 \prod_{r\in R(\gamma)}(u+v q^r)
 \prod_{\substack{r\ge1\\r\notin R(\gamma)}}(1+q^r).
\]
At \(v=1\), the numerator on the right of \eqref{split} is
\((-bz,-aqz;q)_\infty\), so the \(q\)-binomial theorem gives
\eqref{eq:main} with its \(k\)-th summand multiplied by \(u^k\).
At \(u=v=w\) the partition side factors as
\[
 (-q;q)_\infty\prod_{d\ge1}
 (1+bq^{2d-1}+aq^{2d}+wabq^{4d-1}).
\]
The combinations \(b+qa,\ uab,\ vab\) account for all parameter dependence
on the right of \eqref{split}. Indeed, if \(Z(a,b;u,v)\) denotes either side,
then for generic parameters
\[
 Z(a,b;u,v)=Z(a',b';u/v,1),\qquad qa'+b'=qa+b,\quad a'b'=vab ,
\]
as one sees by taking \(qa'\) and \(b'\) to be the roots of
\(t^2-(qa+b)t+qvab\). In particular, the diagonal \(u=v=w\) recovers
the product in \eqref{eq:main} with the corresponding change of colours.
On the partition side, if just one of \(2d-1,2d\) is present, either
choice gives the same reverse ranks for all complete pairs, while the
marks \(u,v\) distinguish the two classes of complete pairs.

The refinement also admits a finite form. Under the bounds \eqref{eq:bound}, the levels in \(U,A,B,D\) are
at most \(K=N-L\), as in the proof of \eqref{eq:finite}.
In \eqref{split} the pairs of indicators \((o_h,e_{h+1})\)
therefore run over \(0\le h<K\), with the single indicator \(o_K\)
contributing \(1+bzq^K\). Restricting the two denominator products
to levels \(0,\ldots,K\) as well gives
\begin{equation}
 \sum_{\substack{\lambda,\gamma\\\text{satisfying }\eqref{eq:bound}}}
 a^e b^o u^k v^c q^{|\lambda|+|\gamma|}
 =
 \sum_{L=0}^{N} q^{T_L}[z^L]\,
 \frac{(1+bzq^K)\displaystyle\prod_{h=0}^{K-1}
       \bigl(1+(b+aq)zq^h+vabz^2q^{2h+1}\bigr)}
      {(z;q)_{K+1}(uabz^2;Q)_{K+1}} .
 \label{eq:finite-split}
\end{equation}
The boundary factor \(1+bzq^K\) retains \(b\) separately. The product over \(h\) is empty when \(K=0\). Setting
\(u=v=1\) recovers the polynomial in \eqref{eq:finite}.

\section{The major index with prescribed pairs}\label{sec:pair-major}
We first keep the four pair counts separate, as required in the
signed proofs. We then specialize the pair weights to count zeros
and ones and use the even-degree case to relate the word
enumeration to the Xu--Ma identities.\par
In a binary word \(w=w_1\cdots w_{2n}\), group the positions into
\((1,2),(3,4),\ldots,(2n-1,2n)\), and let \(A,B,C,D\) count pairs of types
\(00,01,10,11\), in that order. Put
\(\maj(w)=\sum_{i:w_i>w_{i+1}}i\). For a composition of \(n\) write
\(\gb{n}{A,B,C,D}{Q}=\Qn{n}/(\Qn{A}\Qn{B}\Qn{C}\Qn{D})\).

\step{Proposition 2.} For fixed \(A+B+C+D=n\),
\begin{equation}
 \sum_{w}q^{\maj(w)}
 =q^{B(B-1)+C^2}\gb{n}{A,B,C,D}{Q}.                      \label{pairs}
\end{equation}
The sum runs over all orderings of the indicated pairs, and appending
a single \(1\) to each word leaves the polynomial unchanged, while
appending a single \(0\) gives \(q^{2(B+D)}\) times the polynomial in
\eqref{pairs}.
For instance the two words made of one \(01\) and one \(10\) are
\(0110,1001\), of major indices \(3,1\). After appending a zero
the two indices are \(3,5\), giving the predicted shift of the polynomial.

\textit{Proof.} We encode each pair of letters by a loop or an edge between
consecutive vertices, so that the vertex levels record the major index
and we can count the four pair types separately. To construct the
vertices, decorate a word by a weak sequence
\(p_1\ge\cdots\ge p_n\ge0\), of weight \(Q^{|p|}\).
In the odd case set \(p_{n+1}=0\). For each letter put
\[
 v_i=p_{\lceil i/2\rceil}+\#\{j\ge i:w_j>w_{j+1}\},\qquad
 \xi_i=2v_i+1-w_i .
\]
The definitions give two weakly decreasing sequences, with
\(\sum_i v_i=2|p|+\maj(w)\) because each suffix descent contributes
once for every position up to and including that descent. Within
a pair \(v_{2j-1}-v_{2j}\) equals one for \(10\) and zero for every
other type, so the two vertices of a pair take the following forms,
where \(h\ge0\) is the smaller level.
\begin{center}
\begin{tabular}{@{}ccll@{}}
\toprule
 Type & \((\xi_{2j-1},\xi_{2j})\) & Weight & Allowed multiplicity\\
 \midrule
 \(00\)&\((2h+1,2h+1)\)&\(q^{2h}\)&arbitrary\\
 \(01\)&\((2h+1,2h)\)&\(q^{2h}\)&at most one\\
 \(10\)&\((2h+2,2h+1)\)&\(q^{2h+1}\)&at most one\\
 \(11\)&\((2h,2h)\)&\(q^{2h}\)&arbitrary\\\bottomrule
\end{tabular}
\end{center}
An edge between consecutive vertices occurs at most once, since after
its lower endpoint has been written all subsequent vertices are at most
that endpoint. Conversely, given an admissible multiset of loops and
edges, order the pairs by decreasing upper endpoint, placing loops first
at a tie so that the endpoints form a weakly decreasing list. From the
parity of \(\xi_i\) we recover \(w_i\), and we set
\(v_i=\lfloor\xi_i/2\rfloor\). Subtracting the suffix descent counts
then gives a weakly decreasing nonnegative list that is constant
on each pair, with the resulting constants recovering \(p\).

With respective pair weights \(\alpha,\beta,\chi,\delta\), the generating
function for even lengths is therefore
\begin{equation}
 G(t):=\sum_{n\ge0}\frac{t^n}{\Qn{n}}
 \sum_{|w|=2n}\alpha^A\beta^B\chi^C\delta^D q^{\maj(w)}
 =\frac{(-\beta t,-q\chi t;Q)_\infty}{(\alpha t,\delta t;Q)_\infty}.
 \label{independent}
\end{equation}
To extract coefficients, we choose \(B\) distinct nonnegative levels
for \(01\) and \(C\) such levels for \(10\), with arbitrary multisets
for \(00,11\). The two staircases contribute
\(Q^{\binom B2+\binom C2}\), and the additional factor \(q\) for each
\(10\) gives the remaining power of \(q\) in \eqref{pairs}.

The last vertex of an odd word is \(0\) for a final \(1\) and \(1\) for a
final \(0\). The latter choice excludes the \(11\)-loop and the \(01\)-edge
at level zero, which amounts to raising all \(D+B\) levels of these two
types by one and multiplying their weight by \(Q^{B+D}\). This proves
both statements about the last letter.
\hfill\(\square\)

We now apply Proposition~2 to the Rogers--Szeg\H{o} polynomials of even and odd degree.
Let
\[
 H_N(X,Y;q)=\sum_{r+s=N}\gb{N}{r}{q}X^rY^s .
\]
This is the major-index enumerator of binary words weighted by \(X\) for
each zero and \(Y\) for each one. For a short verification, decorate the
individual letters by a weak sequence of \(N\) nonnegative integers
and add suffix descent counts as above. At each resulting level all
zeros precede all ones, so their levels form two independent multisets
whose generating function for fixed \(r,s\) is \(1/(\qn{r}\qn{s})\).
Removing the decorating factor \(1/\qn{N}\) gives the claimed Gaussian
polynomial.

Giving the last letter of an odd word weight \(x_0\) or \(x_1\),
we obtain its paired generating function from the last vertex
argument in the proof of Proposition~2 as
\[
 \left(x_1+x_0\frac{1-\delta t}{1+\beta t}\right)G(t).
\]
On specializing to
\(\alpha=X^2,\ \beta=\chi=XY,\ \delta=Y^2,\ x_0=X,\ x_1=Y\),
the prefactor simplifies to \((X+Y)/(1+XYt)\), so for
\(\varepsilon\in\{0,1\}\),
\begin{equation}
 \sum_{n\ge0}\frac{H_{2n+\varepsilon}(X,Y;q)t^n}{\Qn{n}}
  =(X+Y)^\varepsilon
  \frac{(-q^\varepsilon XYt;q)_\infty}{(X^2t,Y^2t;Q)_\infty}.
  \label{RSprod}
\end{equation}
Expanding its three factors by Euler's identities gives
\begin{equation}
 H_{2n+\varepsilon}(X,Y;q)=(X+Y)^\varepsilon
 \sum_{m+j+\ell=n}\gb{n}{m,j,\ell}{Q}
 (-q;q)_j q^{\binom j2+\varepsilon j}X^{2m+j}Y^{2\ell+j}.  \label{finite}
\end{equation}
Indeed \(\Qn{j}/\qn{j}=(-q;q)_j\). Formula \eqref{RSprod} appears in
\cite[Eqs.~(8.9), (8.11)]{BW}. After homogenizing,
\eqref{finite} is exactly the pair of Lascoux recurrences in
\cite[Eqs.~(8.8a,b)]{BW}. For \(\varepsilon=0\), fixing \(2m+j\) gives
their quadratic transformation \cite[Cor.~2.1, Eq.~(2.5)]{BW}, with
their \(L=n,\ r=m+\ell\), and their \(j=\ell-m\).
Berkovich and Uncu \cite[\S5]{BU} give a partition interpretation of the
related expansion \cite[Thm.~8.1]{BW}.

The refinement \eqref{pairs} also has a short explanation in the
Foata--Zeilberger framework \cite{FZ}. With the pair alphabet
ordered by \(10<00<01<11\), define \(\maj_*(b_1\cdots b_n)\) by ordinary
descents in this order, also counting ties at \(01\) or \(10\) as descents.
For the pair sequence of \(w\),
\begin{equation}
 \maj(w)= C+2\maj_*(b_1\cdots b_n).                         \label{FZeq}
\end{equation}
In fact a descent at position \(i\) of the pair sequence occurs when
the last bit of \(b_i\) exceeds the first bit of \(b_{i+1}\), or when
\(b_{i+1}=10\), and these alternatives are disjoint. Since an internal
descent in pair \(b_j=10\) has position \(2j-1=1+2(j-1)\), the descents
of both kinds give \eqref{FZeq}. The relation is bipartitional, with
two underlined singleton blocks, so for its inversion statistic the
tied \(01\)'s and tied \(10\)'s add \(\binom B2+\binom C2\) inversions
independently of the order. The graphical major-index equidistribution
now gives \eqref{pairs} directly.

\subsection{Two quadratic identities of Xu and Ma}\label{sec:xu-ma}
We next relate the pair decomposition to two identities of Xu and Ma
\cite[Examples~3.10 and~3.11]{XM}. For \(Q=q^2\), let
\[
 A_n(a)=\frac{(aq;Q)_n}{(q,aq;q)_n}.
\]
The following decomposition gives a partition interpretation of
the parameter \(a\), as well as a bound on the number of parts.

\step{Proposition 3.} For \(n\ge0\),
\begin{equation}
 A_n(a)=\sum_{r+2j=n}
 \frac{q^{\binom r2}}{\qn{r}\Qn{j}(aQ;Q)_j}.
 \label{eq:xm-coeff}
\end{equation}

The coefficient identity \eqref{eq:xm-coeff} is a specialization of the
bijective \(q\)-Chu--Vandermonde summation of Corteel and Lovejoy
\cite[Cor.~1.2, Eq.~(1.4)]{CL}. Indeed, write \(n=2m+\varepsilon\),
with \(\varepsilon\in\{0,1\}\). In their notation take
\((q,n,a,c)=(Q,m,-aQ^m,q^{2\varepsilon-1})\) and \(k=m-j\).
Reversing the finite numerator in their summand and dividing both
sides by \((q;Q)_\varepsilon\Qn{m}(aQ;Q)_m\) gives \eqref{eq:xm-coeff}.
The proof below pairs the rows of the
conjugate diagram and records both the marked parts and the total
number of parts.

\textit{Proof.}
For \(n\ge1\) write
\[
 A_n(a)=\frac{1}{1-q^n}
 \prod_{i=1}^{n-1}\frac{1-aq^{2i+1}}{(1-q^i)(1-aq^{i+1})}.
\]
For each \(i<n\) the corresponding factor allows either ordinary parts
of size \(i\) or marked parts of size \(i+1\), with arbitrary multiplicity
in either case. Ordinary parts of size \(n\) are unrestricted. Write
\(\lambda\) and \(\mu\) for the ordinary and marked partitions,
respectively, so that their weight is
\(a^{\ell(\mu)}q^{|\lambda|+|\mu|}\).

Subtract one from each marked part, combine the two partitions,
and conjugate to obtain row lengths \(z_1\ge\cdots\ge z_n\ge0\),
padding with zeros. A positive gap between consecutive row lengths is
marked if the columns of the corresponding height came from \(\mu\).
All other gaps, including the exterior gaps above and below the
observed row lengths, are ordinary.

At each distinct row length \(v\), let \(m(v)\) be its multiplicity
and let \(\delta(v)\) equal one if the gaps immediately above and below
\(v\) are of different types and zero otherwise. Remove one copy of
\(v\) if \(m(v)+\delta(v)\) is odd. The removed lengths form a set \(D\)
of distinct nonnegative integers. Since the number of retained copies
at \(v\) has parity \(\delta(v)\), the parity of the number of retained
rows above each gap is one exactly when that gap is marked. In
particular, the total number of retained rows is even.

Write the retained lengths as \(e_1\ge\cdots\ge e_{2j}\), set
\(e_{2j+1}=0\), and put \(g_k=e_k-e_{k+1}\) for \(1\le k\le 2j\).
Form even partitions \(\eta,\rho\) by using \(g_{2i}\) and \(g_{2i-1}\)
copies of the part \(2i\), respectively. The gaps between \(e_{2i-1}\)
and \(e_{2i}\) account for all the marked columns, so that
\[
 \ell(\mu)=\ell(\rho)=\sum_{i=1}^j g_{2i-1},\qquad
 |\lambda|+|\mu|
 =\sum_{v\in D}v+|\eta|+|\rho|.
\]
Indeed, \(\sum_k e_k=\sum_k k g_k\), and the unit subtracted from each
marked part accounts for the shift from \(2i-1\) to \(2i\).

To invert the construction, read the \(g_k\) from \(\eta,\rho\), recover
the \(e_k\) by summing the gaps, and merge these lengths with \(D\).
Mark a positive gap when an odd number of the retained lengths lie
above it. At each length \(v\) this restores the parity condition
that determines whether \(v\) belongs to \(D\). Conjugating and
restoring the unit in every marked part recovers \(\lambda,\mu\).
For instance, \(\lambda=(3)\), \(\mu=(3,3,2)\) and \(n=4\) give the row
lengths \((4,3,1,0)\), with the first two gaps marked. The retained
rows are \((4,1)\), and \(D=\{3,0\}\), \(\eta=(2)\) and \(\rho=(2,2,2)\).

If \(r=\#D\), then \(r+2j=n\), and the three independent choices of
\(D,\eta,\rho\) give the factors of the summand in \eqref{eq:xm-coeff}.
For \(n=0\) all the objects are empty.
\hfill\(\square\)

At \(a=Q^M\), \(M\ge0\), the same objects recover the even case of
\eqref{finite}. Shift the parts of \(\rho\) by \(2M\), which absorbs
the weight \(Q^{M\ell(\rho)}\), and adjoin an independent even partition
with parts at most \(2M\). Halving and conjugating gives \(M+j\) levels
for the \(00\)-loops, padding with zeros. Halving and conjugating
\(\eta\) gives \(j\) levels for the \(11\)-loops. Each entry \(2h\)
of \(D\) gives a \(01\)-edge at lower level \(h\), and each entry
\(2h+1\) gives a \(10\)-edge at lower level \(h\), as in the table
in the proof of Proposition~2. The resulting word has length \(2(M+n)\) and \(n\)
ones. Thus the index \(j\) in \eqref{eq:xm-coeff} corresponds to the
number of \(11\)-pairs in this specialization.

For \(|q|<1\) and generic \(a\), summing \eqref{eq:xm-coeff} against
\(t^n\) for \(|t|<1\) gives Xu and Ma's
\cite[Eq.~(3.18)]{XM}
\begin{equation}
 \sum_{n\ge0}t^n A_n(a)
 =(-t;q)_\infty\sum_{j\ge0}\frac{t^{2j}}{\Qn{j}(aQ;Q)_j}.
 \label{eq:xm18}
\end{equation}
For their other identity, multiply \eqref{eq:xm-coeff} by
\(q^n(b;q)_n\) and sum over \(n\). Splitting \((b;q)_{2j+r}\)
as \((b;q)_{2j}(bQ^j;q)_r\) leaves the sum
\[
 \sum_{r\ge0}\frac{q^{\binom{r+1}{2}}(bQ^j;q)_r}{\qn{r}}
 =(-q;q)_\infty(bqQ^j;Q)_\infty
\]
by Lebesgue's identity, for which a bijective proof is given by
Fu~\cite{AMFu}. Using
\((b;q)_{2j}(bqQ^j;Q)_\infty=(b;Q)_j(bq;Q)_\infty\)
gives Xu and Ma's \cite[Eq.~(3.17)]{XM}
\begin{equation}
 \sum_{n\ge0}q^n(b;q)_n A_n(a)
 =(-q;q)_\infty(bq;Q)_\infty
    \sum_{j\ge0}\frac{Q^j(b;Q)_j}{\Qn{j}(aQ;Q)_j}.
 \label{eq:xm17}
\end{equation}

The bijection also records the total number of parts, since the largest
original row length is the larger of \(\max D\) and
\(\ell(\eta)+\ell(\rho)\), with the maximum of an empty set taken to
be zero. Thus, if \(A_{n,H}(a)\) is the generating polynomial of
\((\lambda,\mu)\) with \(\ell(\lambda)+\ell(\mu)\le H\), then
\begin{equation}
 \sum_{n\ge0}t^n A_{n,H}(a)
 =(-t;q)_{H+1}\sum_{j\ge0}t^{2j}[z^H]\,
   \frac{1}{(z;Q)_{j+1}(azQ;Q)_j}.
 \label{eq:xm-bounded}
\end{equation}
Here the first factor chooses \(D\) from \(\{0,\ldots,H\}\).
In the coefficient of \(z^H\), each part of either even partition
has weight \(z\), with the factor \(1/(1-z)\) allowing fewer than
\(H\) parts. Multiplying the coefficient of \(t^n\) by
\((b;q)_n\) also retains the weight used in \eqref{eq:xm17}.

Finally, if each ordinary part is given weight \(d\), the same
product over \(i\) gives, for \(n\ge1\),
\[
 \frac{1-aq}{1-adq}\,
 \frac{(adq;Q)_n}{(dq,aq;q)_n}.
\]
This accounts for the extra parameter in the summand on the
left of \cite[Eq.~(3.15)]{XM}.

\section{A common proof of the signed identities}\label{sec:signed}
Take \(\varepsilon=0\) for \eqref{eq:wyr-even} and \(\varepsilon=1\)
for \eqref{eq:wyr-odd}, and put \(u=-xy,\ v=y/q^\varepsilon\).
With \(N'=j+k+\ell\), the left side in each case becomes
\begin{equation}
 S_\varepsilon=\sum_{j,k,\ell\ge0}
 \frac{(-1)^k (u^2;Q)_k\, u^j(q^\varepsilon v)^{j+2\ell}
 q^{N'(N'-1)+\ell^2+(1+2\varepsilon)k}}
 {\qn{j}\Qn{k}\Qn{\ell}} .                                   \label{signed}
\end{equation}
Clearing the odd denominator, their two identities become
\begin{align}
 (u+v)^\varepsilon\frac{S_\varepsilon}{(q;Q)_\infty}
  &=\sum_{\substack{r,s\ge0\\r+s\equiv\varepsilon\ (2)}}
     \frac{q^{\binom r2+\binom s2}u^rv^s}{\qn{r}\qn{s}}\notag\\
  &=\tfrac12\big\{(-u,-v;q)_\infty+
                    (-1)^\varepsilon(u,v;q)_\infty\big\}.     \label{WYR}
\end{align}
The cleared form applies also at \(u+v=0\) in the odd case. The second equality selects the parity of the total number of parts
in two strict partitions into nonnegative parts, one of each colour.
The factor \(1/(q;Q)_\infty=(-q;q)_\infty\) counts the unmarked
strict partition in \eqref{eq:main}, which gives the ordinary odd
parts used below upon splitting each distinct part \(2^a t\), with
\(t\) odd, into \(2^a\) copies of \(t\).

It thus suffices to prove the first equality in \eqref{WYR}. We shall
first cancel terms of opposite sign on the series side and then, for each
total degree, match the surviving objects with the two coloured partitions
on the right. To isolate the sign, we use the finite \(q\)-binomial expansion
\[
 \frac{(-1)^k(u^2;Q)_k}{\Qn{k}}=
 \sum_{m+h=k}\frac{(-1)^h u^{2m}q^{m(m-1)}}{\Qn{m}\Qn{h}}.
\]
To read this expansion bijectively, choose a subset of
\(\{0,\ldots,k-1\}\) in the numerator and a weakly decreasing \(k\)-tuple
in the denominator. For each selected \(p\), add a column of height
\(p\) and flag row \(p+1\). Since each flag is then the first row of
its size, the flagged entries form \(m\) distinct nonnegative levels,
while the unflagged entries form a multiset of size \(h\). Merging
the levels with flags first in a tie recovers the selected positions
and the columns. Removing the staircase of the flagged
levels gives \(Q^{\binom m2}\), and the sign is \((-1)^{k+m}=(-1)^h\).

To define the involution, set \(n=m+j+\ell\). The factors depending on \(h\)
now have total weight
\[
 (-1)^h \frac{q^{h^2+2(n+\varepsilon)h}}{\Qn{h}} .
\]
They describe \(h\) distinct odd parts at least \(2(n+\varepsilon)+1\),
each carrying a minus sign, while the factor \(1/(q;Q)_\infty\) in
\eqref{WYR} allows arbitrary ordinary odd parts. Among the parts in
either list of size at least \(2(n+\varepsilon)+1\), choose the least
size that occurs. If it occurs in the signed list, transfer that part
to the ordinary list, and otherwise transfer one ordinary copy to
the signed list. Since the multiset union is preserved, the same
size is chosen on the second application, which makes the map
a sign-reversing involution. The survivors have only ordinary
odd parts of size at most \(2(n+\varepsilon)-1\).

The surviving homogeneous term of degree \(2n\) in
\(S_\varepsilon/(q;Q)_\infty\) is therefore
\begin{equation}
 K_{n,\varepsilon}=\frac{1}{(q;Q)_{n+\varepsilon}}\!
 \sum_{m+j+\ell=n}
 \frac{q^{n(n-1)+m^2+\ell^2+\varepsilon(2n-j)}u^{2m+j}v^{2\ell+j}}
      {\Qn{m}\qn{j}\Qn{\ell}} .                              \label{survive}
\end{equation}
In particular, the surviving coefficients are nonnegative.

To identify the surviving coefficients in degree \(N=2n+\varepsilon\),
we prove the homogeneous identity
\begin{equation}
 (u+v)^\varepsilon K_{n,\varepsilon}
 =\sum_{r+s=N}\frac{q^{\binom r2+\binom s2}u^rv^s}
                        {\qn{r}\qn{s}} .                       \label{finish}
\end{equation}
The right-hand side counts pairs of strict partitions into nonnegative
parts with \(N\) parts altogether, assigning weight \(u\) to each part
of colour \(0\) and \(v\) to each part of colour \(1\). In particular,
zero itself may occur once in each colour. We describe how to recover
from such a pair the three lists of lengths \(m,j,\ell\) and the odd
partition in \eqref{survive}, together with the terminal colour counted
by \(u+v\) when \(N\) is odd.

To record the colours and the gaps between consecutive parts, merge the two partitions into a list \(t_1\ge\cdots\ge t_N\), placing
colour \(1\) before colour \(0\) at a tie, and write \(w_1\cdots w_N\)
for the resulting colour word. Since equality of successive sizes is
allowed precisely at a descent \(10\), the integers
\[
 s_i=t_i-t_{i+1}-\one_{\{w_i\le w_{i+1}\}}\quad(1\le i<N),
 \qquad s_N=t_N\quad(N>0)
\]
are nonnegative. Summing the successive differences with their
multiplicities gives
\[
 \sum_{i=1}^N t_i=\binom N2-\maj(w)+\sum_{i=1}^N i s_i .
\]
For each odd \(i\), put \(s_i\) copies of \(i\) into a partition
\(\omega\), whose parts are thus at most \(2(n+\varepsilon)-1\).
The even-indexed gaps contribute \(2\sum_{i=1}^n p_i\), where
\(p_i=\sum_{a=i}^n s_{2a}\).

To assign levels to the pairs, form \(b_i=w_{2i-1}w_{2i}\) for \(1\le i\le n\), retaining the last bit
\(e=w_N\) in odd degree. Reverse the pair order of \eqref{FZeq}, so that
\(11<01<00<10\), and for \(i<n\) set \(\delta_i=1\) if \(b_i>b_{i+1}\)
or if \(b_i=b_{i+1}\) is \(00\) or \(11\), and zero otherwise.
When \(n>0\), set \(\delta_n=0\) in even degree and
\(\delta_n=\one_{\{\operatorname{last}(b_n)\le e\}}\) in odd degree.
If \(C\) counts the \(10\) pairs, then
\[
 \binom N2-\maj(w)=n^2-C+2\sum_{i=1}^n i\delta_i .
\]
Indeed, \(\delta_i\) for \(i<n\) is the complement of the descent
indicator in \eqref{FZeq}, so the even case follows from
\(\binom{2n}{2}-2\binom n2=n^2\), and appending \(e\) adds
\(2n\delta_n\) to the complementary major index.

Give \(b_i\) the level \(h_i=p_i+\sum_{a=i}^n\delta_a\), so that the
total size of the two partitions is \( |\omega|+n^2-C+2\sum_i h_i\).
Within each of the types \(00,11\) the levels are distinct, whereas
within \(01,10\) they may repeat. At equal levels the pairs are in
increasing order. Thus in even degree all four types may occur at
level zero, while in odd degree a terminal \(1\) excludes all four and
a terminal \(0\) excludes precisely \(00,10\), the two largest types.
Conversely, ordering the pairs by decreasing level, using increasing
pair order at a tie, and subtracting the suffix sums of the \(\delta_a\)
recovers \(p_1\ge\cdots\ge p_n\ge0\). Indeed, successive levels drop by
at least \(\delta_i\), and the terminal condition gives \(h_n\ge\delta_n\)
when \(n>0\).

In odd degree, if \(e=0\) and \(11\) occurs at level zero, replace that
pair by \(01\) and change the terminal bit to \(1\). This preserves
both colour counts, the levels, and \(C\). Now \(01\) is the only type
allowed at level zero, where its multiplicity is arbitrary, and the
terminal bit may have either value. Indeed, if the resulting terminal
bit is \(1\) and \(01\) occurs at level zero, replacing one such pair
by \(11\) and restoring the terminal \(0\) reverses the change.
In all other cases the pairs and the terminal bit were already in
their required form.

To read off the data of the fixed point, let \(m,\ell\) count the pairs \(00,11\), respectively, after the terminal
change when one is needed, and let \(j\) count the mixed pairs.
From the increasing list of levels for each of \(00,11\), subtract
\(\varepsilon,\varepsilon+1,\ldots\) to obtain weakly increasing
nonnegative lists \(I,L\) of lengths \(m,\ell\). For the mixed pairs
use the entries
\[
   2h+1-\varepsilon\quad\text{for \(01\) at level \(h\)},\qquad
   2h-\varepsilon\quad\text{for \(10\) at level \(h\)} .
\]
In increasing order these form an arbitrary weak list \(J\) of length
\(j\), since adding \(\varepsilon\) and taking parity recovers the type
and hence the level. If \(B\) counts the \(01\) pairs, the mixed pairs
contribute \(|J|+\varepsilon j-B\) to \(2\sum_i h_i\). Restoring the
two pure staircases and using \(B+C=j\) and \(m+j+\ell=n\), we obtain
the total size
\[
 n(n-1)+m^2+\ell^2+\varepsilon(2n-j)
       +2|I|+|J|+2|L|+|\omega| .
\]
The pairs contribute \(u^{2m+j}v^{2\ell+j}\), with the terminal bit
accounting for the remaining colour in odd degree. These are precisely
the weights in \((u+v)^\varepsilon K_{n,\varepsilon}\).

To reverse the construction, restore the staircases and decode \(J\),
undo the terminal change when required, and sort the levelled pairs as
above. Then \(s_{2i}=p_i-p_{i+1}\), with \(p_{n+1}=0\), and \(\omega\)
gives all odd-indexed gaps, so the colour word and the gaps reconstruct
the two original partitions. At \(N=0\) all data are empty, while at
\(N=1\) the terminal bit gives the colour and the multiplicity of \(1\)
in \(\omega\) gives the size. This proves \eqref{finish}, and summing
over \(n\) gives \eqref{WYR}.

For example, the partitions \((0)\) of colour \(0\) and \((1,0)\) of
colour \(1\) give the word \(110\), with all \(s_i=0\). Its pair \(11\)
at level zero and terminal \(0\) become \(01\) at level zero and
terminal \(1\), giving \(m=\ell=0,\ j=1,\ J=(0)\) and weight \(uv^2q\).

\begingroup\emergencystretch=3em
For \(q\ne0\), replacing \(q\) by \(q^{-1}\) in \eqref{finite} identifies
the left-hand side of \eqref{finish} with
\(q^{\binom N2}H_N(u,v;q^{-1})/\qn{N}\). Indeed,
\(\qn{N}=\Qn{n}(q;Q)_{n+\varepsilon}\), and the reciprocal Gaussian
multinomial together with
\((-q^{-1};q^{-1})_j=q^{-T_j}(-q;q)_j\) gives the exponent
\[
 \binom{2n+\varepsilon}{2}-\binom j2-\varepsilon j-T_j
       -2(mj+m\ell+j\ell)
 =n(n-1)+m^2+\ell^2+\varepsilon(2n-j).
\]
Expanding \(H_N\) in reciprocal Gaussian coefficients now yields the
right-hand side of \eqref{finish}, since
\(\binom N2-rs=\binom r2+\binom s2\) for \(r+s=N\).\par\endgroup

\appendix
\section{Longer monotone blocks}\label{app:long-blocks}
The vertex description extends to longer blocks in which the letter
changes at most once. In such a block, the
two constant words and the two possible directions of change play the
roles of the four pair types. For \(d\ge2\) let \(\mathcal W_{d,n}\) consist of binary words of length
\(dn\) in which each disjoint block of length \(d\) changes letter at most
once. Put \(A_d=\sum_{p=1}^{d-1}X^{d-p}Y^p\) and
\(B_d=\sum_{p=1}^{d-1}q^p X^{d-p}Y^p\). The vertex encoding gives
\begin{equation}
 \sum_{n\ge0}\frac{t^n}{(q^d;q^d)_n}
 \sum_{w\in\mathcal W_{d,n}} q^{\maj(w)}X^{\#0(w)}Y^{\#1(w)}
 =\frac{(-A_dt,-B_dt;q^d)_\infty}
        {(X^dt,Y^dt;q^d)_\infty}.                            \label{long}
\end{equation}
Use one decorating level \(p_j\) on all \(d\) letters of block \(j\),
so that a constant block gives a repeatable loop at a vertex. A block
\(0^{d-p}1^p\) crosses the edge \(2h+1\to2h\) and contributes
\(q^{dh}X^{d-p}Y^p\), while a block \(1^p0^{d-p}\) crosses
\(2h+2\to2h+1\) and contributes \(q^{dh+p}X^{d-p}Y^p\).
Each edge occurs at most once, and its run length \(p\) specifies
its repeated endpoints, so sorting and removing the decoration
as in the proof of Proposition~2 gives the inverse. At \(d=2\) all
binary words are admitted and \eqref{long} gives the even case of
\eqref{RSprod}. For \(d\ge3\) the condition on each block is essential.





\subsection*{Acknowledgements}
The first author was supported by the ``Zhi Xing Huan Yu'' Scholarship of Chongqing University. The second author was partially supported by the Austrian Science Fund (FWF), grant 10.55776/P32305.

\subsection*{Declaration of AI use}
The authors used OpenAI's ChatGPT to assist in developing and checking the
bijective proof and finite refinement in the subsection on Xu and Ma's
identities, and in revising the exposition. The authors reviewed the arguments
and the final text and take responsibility for the manuscript.


\end{document}